\documentclass[11pt,a4paper]{article}

\usepackage[utf8]{inputenc}
\usepackage[T1]{fontenc}
\usepackage[english]{babel}

\usepackage{amsmath,amssymb,amsthm}
\usepackage{geometry}
\usepackage{graphicx}

\usepackage[expansion=false]{microtype}

\usepackage[hidelinks]{hyperref}

\newtheorem{theorem}{Theorem}[section]
\newtheorem{lemma}[theorem]{Lemma}
\newtheorem{proposition}[theorem]{Proposition}

\theoremstyle{definition}
\newtheorem{definition}[theorem]{Definition}
\newtheorem{example}[theorem]{Example}
\newtheorem{algorithm}[theorem]{Algorithm}

\theoremstyle{remark}
\newtheorem{remark}[theorem]{Remark}

\newcommand{\N}{\mathbb{N}}
\newcommand{\Nzero}{\mathbb{N}_0}

\newcommand{\F}{\mathbb{F}}

\newcommand{\pascalfigure}[1]{%
	\IfFileExists{#1}{%
		\includegraphics[width=\linewidth]{#1}%
	}{%
		\fbox{%
			\parbox[c][3.5cm][c]{0.88\linewidth}{%
				\centering
				Figure file not found:\par
				\smallskip
				\texttt{\detokenize{#1}}%
			}%
		}%
	}%
}

\title{A Kronecker-product construction of matrices with
	border-regularity and triangular properties}

\author{Roswitha Hofer\thanks{%
		Institute of Financial Mathematics and Applied Number Theory,
		Johannes Kepler University Linz,
		Altenbergerstr.~69, 4040 Linz, Austria.
		E-mail:
		\href{mailto:roswitha.hofer@jku.at}
		{\texttt{roswitha.hofer@jku.at}}.}}

\date{\today}

\begin{document}
	
	\maketitle
	
	\begin{abstract}
		We study two properties of square matrices over a field:
		the nonsingularity of all top-anchored cyclic contiguous
		square submatrices, and the analogous property for
		left-anchored submatrices. We prove that each
		property is preserved under the Kronecker product. We also consider
		upper-antidiagonal-triangular matrices and upper-triangular
		matrices, and observe that each of these zero patterns is
		preserved under the Kronecker product. Consequently,
		iterated Kronecker products yield families of matrices
		with any of these properties, provided that the ingredient
		matrices have the corresponding property. Under a
		normalization of the upper-left entries, the construction
		produces nested finite matrices and a well-defined infinite
		matrix. The top-anchored and left-anchored cyclic
		properties then yield the corresponding noncyclic properties
		of the infinite matrix. Examples include suitable truncations
		of the Pascal matrix reduced modulo a prime and of the binary
		Pascal matrix interpreted over an arbitrary field. The
		study of the border-regularity and a triangular property for matrix families is motivated by applications to normal numbers
		and affine necklaces.
	\end{abstract}
	
	
	
	\section{Introduction}
	
	The Pascal matrix over the integers is the infinite matrix
	\[
	\mathcal{P}
	=
	\left(\binom{i+j}{j}\right)_{i,j\geq 0}.
	\]
	Its reduction modulo a prime \(p\) occurs in constructions of
	numbers and sequences with prescribed distribution properties,
	including normal numbers and digital sequences; see, for example,
	\cite{Levin1999,HL2022,HL2023,Faure1982}.
	
\begin{figure}[htbp]
		\centering
		\begin{minipage}{0.31\textwidth}
			\centering
			\pascalfigure{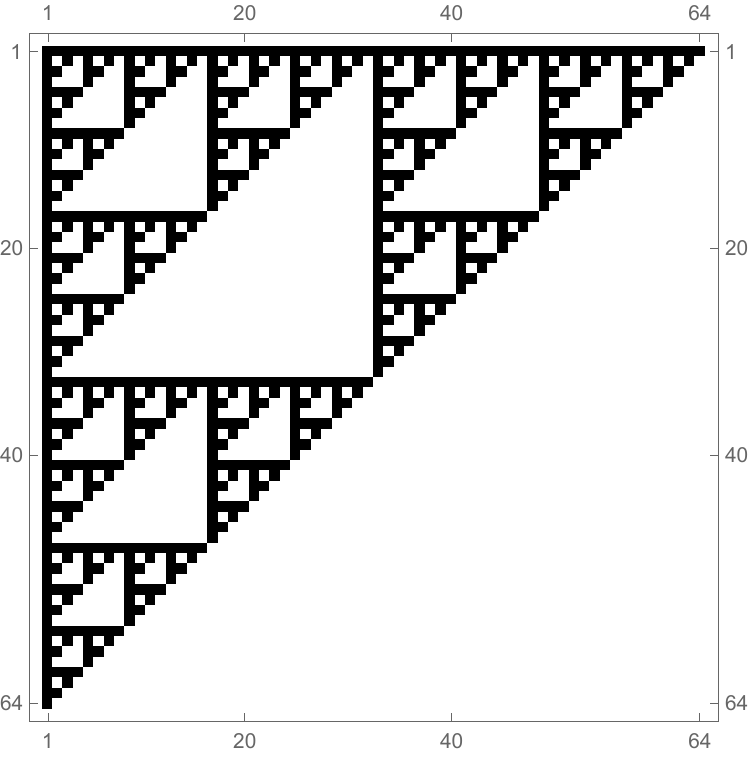}
		\end{minipage}
		\hfill
		\begin{minipage}{0.31\textwidth}
			\centering
			\pascalfigure{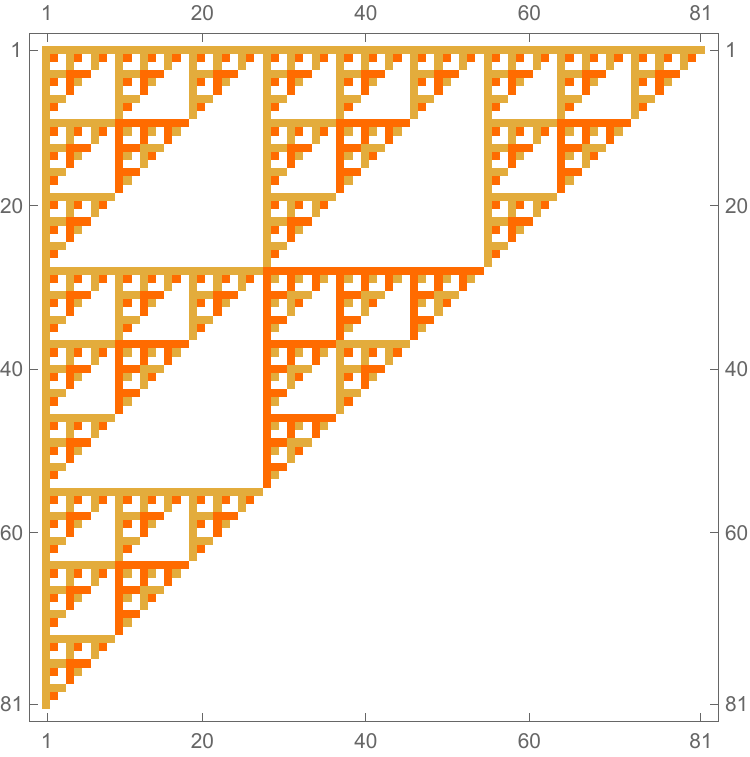}
		\end{minipage}
		\hfill
		\begin{minipage}{0.31\textwidth}
			\centering
			\pascalfigure{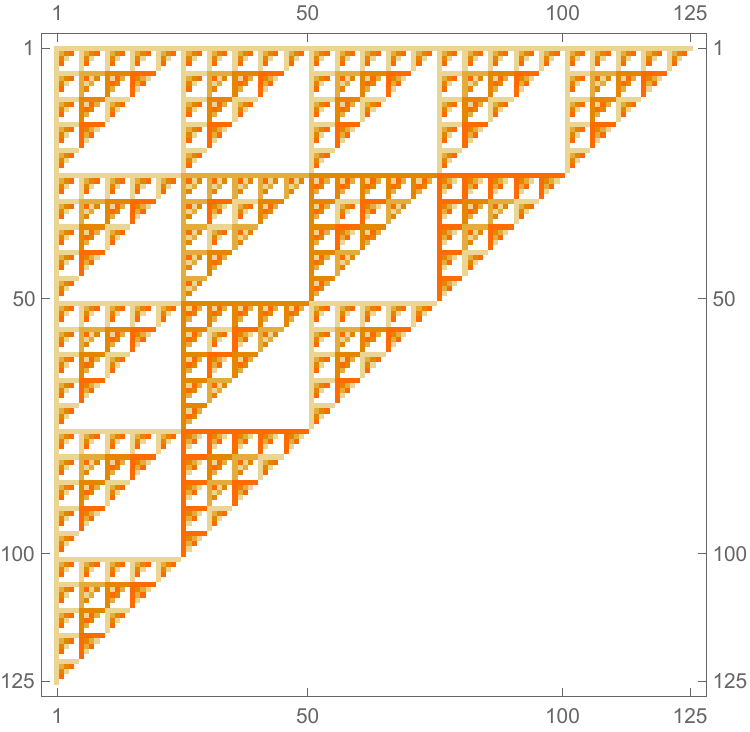}
		\end{minipage}
		\caption{Upper-left submatrices of the Pascal matrix
			reduced modulo \(2\), \(3\), and \(5\), respectively.
			Their sizes are \(2^6\times 2^6\), \(3^4\times 3^4\),
			and \(5^3\times 5^3\).}
		\label{fig:PM}
	\end{figure}

	Figure~\ref{fig:PM} illustrates selected upper-left submatrices
	of the Pascal matrix reduced modulo \(2\), \(3\), and \(5\).
	Their recursive structure is related to Lucas's theorem.
	For nonnegative integers \(m,n\) with base-\(p\) expansions
	\[
	m=\sum_{r=0}^{k}m_rp^r,
	\qquad
	n=\sum_{r=0}^{k}n_rp^r,
	\qquad
	0\leq m_r,n_r<p,
	\]
	Lucas's theorem states that
	\[
	\binom{m}{n}
	\equiv
	\prod_{r=0}^{k}\binom{m_r}{n_r}
	\pmod p.
	\]
	Here \(\binom{m_r}{n_r}=0\) when \(m_r<n_r\).
	
	A second matrix relevant to the constructions of normal numbers \cite{BecherCarton2019,HL2023} and digital sequences \cite{Hofer25} is the binary
	Pascal matrix \(\mathcal{P}\bmod 2\), with its entries \(0\) and
	\(1\) interpreted in another field. In particular, when working
	over \(\F_p\), one should distinguish between
	\(\mathcal{P}\bmod p\) and the binary matrix
	\(\mathcal{P}\bmod 2\) interpreted entrywise in \(\F_p\).
	The latter interpretation does not assert the existence of a
	field embedding from \(\F_2\) into \(\F_p\).
	The Pascal-type matrix \(\mathcal{P}\bmod 2\) also arises in the study of nested perfect
	necklaces and related normal-number constructions; see
	\cite{BecherWodka2026}.

	The constructions of numbers and sequences rely on nonsingularity and zero-pattern properties of specific submatrices of \(\mathcal{P}\bmod 2\) and of \(\mathcal{P}\bmod p\) in order to obtain their prescribed distribution properties. This motivates the search for broader matrix
	families that share the relevant nonsingularity and zero-pattern
	properties of \(\mathcal{P}\bmod 2\) and \(\mathcal{P}\bmod p\).
	
	In this paper, we distinguish between top-anchored and
	left-anchored border conditions for infinite matrices. For a finite matrix, the
	conditions require certain cyclic contiguous square submatrices
	to be nonsingular. Our principal observation is that each of
	these two conditions is preserved separately under the
	Kronecker product, independently of any zero-pattern
	condition.
	
	We also consider two triangular zero patterns:
	upper-antidiagonal-triangularity and the usual
	upper-triangularity with respect to the main diagonal.
	Each is preserved under the Kronecker product.
	
	Iterated Kronecker products therefore give a recursive
	construction of matrices with any of these properties.
	If the ingredient matrices are suitably normalized, the
	construction also yields an infinite matrix whose
	top-anchored or left-anchored contiguous border submatrices
	are nonsingular, provided that the corresponding finite
	cyclic property holds.
	
	Section~\ref{sec:2} introduces the definitions.
	Section~\ref{sec:3} presents the construction and proves
	its closure properties. Section~\ref{sec:examples}
	discusses the Pascal matrices \(\mathcal{P}\bmod p\) and \(\mathcal{P}\bmod 2\) as examples achieved via our algorithm over $\mathbb{F}_p$ and compares our nonsingularity conditions on matrices with the concept  of superregular matrices introduced in coding theory. 
	
	Throughout, \(K\) denotes a field,
	\(\N=\{1,2,\ldots\}\), and
	\(\Nzero=\{0,1,2,\ldots\}\).
	All matrix indices start at zero.
	
	\section{Border-regularity and triangular zero patterns}
	\label{sec:2}
	
	\begin{definition}[Finite matrices]
		\label{def:finite}
		Let \(m\in\N\), and let
		\[
		A=(a_{i,j})_{0\leq i,j<m}\in K^{m\times m}.
		\]
		
		The matrix \(A\) is called
		\emph{upper-antidiagonal-triangular} if
		\begin{equation}
			a_{i,j}=0
			\qquad
			\text{whenever }i+j\geq m.
			\tag{P1a}
			\label{eq:P1a}
		\end{equation}
		
		The matrix \(A\) is called
		\emph{upper-triangular} if
		\begin{equation}
			a_{i,j}=0
			\qquad
			\text{whenever }i>j.
			\tag{P1b}
			\label{eq:P1b}
		\end{equation}
		
		The matrix \(A\) is called
		\emph{top-anchored cyclically border-regular} if, for every
		\(s\in\{1,\ldots,m\}\),
		\begin{equation}
			\det\left(
			a_{i,(c+j)\bmod m}
			\right)_{0\leq i,j<s}
			\neq 0
			\qquad
			\text{for every }0\leq c<m.
			\tag{P2a}
			\label{eq:P2a}
		\end{equation}
		
		The matrix \(A\) is called
		\emph{left-anchored cyclically border-regular} if, for every
		\(s\in\{1,\ldots,m\}\),
		\begin{equation}
			\det\left(
			a_{(r+i)\bmod m,j}
			\right)_{0\leq i,j<s}
			\neq 0
			\qquad
			\text{for every }0\leq r<m.
			\tag{P2b}
			\label{eq:P2b}
		\end{equation}
		
		The matrices appearing in \eqref{eq:P2a} are the
		top-anchored cyclic contiguous square submatrices of \(A\).
		Those appearing in \eqref{eq:P2b} are the
		left-anchored cyclic contiguous square submatrices of \(A\).
	\end{definition}
	
	The main antidiagonal consists of the entries with
	\(i+j=m-1\). Thus \eqref{eq:P1a} prescribes zeros strictly
	below this antidiagonal. In contrast, \eqref{eq:P1b}
	prescribes zeros below the main diagonal.
	
	The cyclic convention includes the non-wrapping case.
	For a top-anchored submatrix, actual wrap-around occurs
	precisely when \(c+s>m\); for a left-anchored submatrix,
	it occurs when \(r+s>m\).
	
	\begin{remark}
		\label{rem:basic}
		Either one of the two cyclic border properties implies
		that \(A\) is nonsingular: take \(s=m\) and offset zero
		in the corresponding condition.
		
		Taking \(s=1\) in \eqref{eq:P2a} shows that every entry
		in the first row of a top-anchored cyclically
		border-regular matrix belongs to \(K^\times\).
		Similarly, \eqref{eq:P2b} with \(s=1\) shows that
		every entry in the first column of a left-anchored
		cyclically border-regular matrix belongs to \(K^\times\).
		In particular, either property implies \(a_{0,0}\neq 0\).
		
		If \(A\) is nonsingular and upper-antidiagonal-triangular,
		then all entries on its main antidiagonal are nonzero.
		If \(A\) is nonsingular and upper-triangular, then all
		entries on its main diagonal are nonzero.
		
		Transposition interchanges the two cyclic border properties:
		\(A\) is top-anchored cyclically border-regular if and only
		if \(A^{\mathsf T}\) is left-anchored cyclically
		border-regular. Transposition preserves the
		upper-antidiagonal-triangular zero pattern. It changes
		an upper-triangular matrix into a lower-triangular matrix.
	\end{remark}
	
	\begin{remark}[Compatibility of the properties]
		\label{rem:compatibility}
		For \(m>1\), an upper-triangular \(m\times m\) matrix
		cannot be left-anchored cyclically border-regular.
		Indeed, upper-triangularity gives \(a_{1,0}=0\), whereas
		the left-anchored condition with \(s=1\) and \(r=1\)
		requires \(a_{1,0}\neq 0\).
		
		In contrast, upper-triangularity can be combined with
		top-anchored cyclic border-regularity; see
		Example~\ref{ex:upper-triangular}.
		The results below treat the properties independently and
		may be combined whenever their assumptions are compatible.
	\end{remark}
	
	\begin{definition}[Infinite matrices]
		\label{def:infinite}
		Let
		\[
		\mathcal{M}=(b_{i,j})_{i,j\geq 0}
		\]
		be an infinite matrix over \(K\).
		
		The matrix \(\mathcal{M}\) is called
		\emph{top-anchored border-regular} if, for every
		\(s\in\N\) and every \(c\in\Nzero\),
		\[
		\det(b_{i,c+j})_{0\leq i,j<s}\neq 0.
		\]
		
		The matrix \(\mathcal{M}\) is called
		\emph{left-anchored border-regular} if, for every
		\(s\in\N\) and every \(r\in\Nzero\),
		\[
		\det(b_{r+i,j})_{0\leq i,j<s}\neq 0.
		\]
		No cyclic indexing is used in these infinite-matrix
		definitions.
		
		Let \((m_k)_{k\geq 1}\) be a strictly increasing sequence
		of positive integers. We call \(\mathcal{M}\)
		\emph{\((m_k)\)-upper-antidiagonal-triangular} if every
		upper-left \(m_k\times m_k\) submatrix is
		upper-antidiagonal-triangular; equivalently, for every
		\(k\geq 1\),
		\[
		b_{i,j}=0
		\qquad
		\text{whenever }
		0\leq i,j<m_k
		\text{ and }
		i+j\geq m_k.
		\]
		
		The infinite matrix \(\mathcal{M}\) is called
		\emph{upper-triangular} if
		\[
		b_{i,j}=0
		\qquad
		\text{whenever }i>j.
		\]
	\end{definition}
	
	\begin{remark}
		Transposition interchanges the two infinite border
		properties: \(\mathcal{M}\) is top-anchored
		border-regular if and only if \(\mathcal{M}^{\mathsf T}\)
		is left-anchored border-regular.
	\end{remark}
	
	\section{A Kronecker-product construction}
	\label{sec:3}
	
	\begin{algorithm}[Recursive construction]
		\label{algo:1}
		Let
		\[
		A^{(k)}
		=
		\bigl(a^{(k)}_{i,j}\bigr)_{0\leq i,j<d_k}
		\in K^{d_k\times d_k},
		\qquad d_k\geq 2,
		\qquad k\geq 1.
		\]
		Set
		\[
		m_0=1,
		\qquad
		m_\ell=\prod_{k=1}^{\ell}d_k
		\quad(\ell\geq 1),
		\]
		and define
		\[
		M^{(0)}=(1),
		\qquad
		M^{(\ell)}=A^{(\ell)}\otimes M^{(\ell-1)}
		\quad(\ell\geq 1).
		\]
		Thus
		\[
		M^{(\ell)}
		=
		A^{(\ell)}\otimes A^{(\ell-1)}
		\otimes\cdots\otimes A^{(1)}
		\in K^{m_\ell\times m_\ell}.
		\]
		
		If \(a^{(k)}_{0,0}=1\) for every \(k\), then the
		upper-left block of \(M^{(\ell)}\) of size
		\(m_{\ell-1}\times m_{\ell-1}\) is \(M^{(\ell-1)}\).
		The matrices are therefore nested and define an infinite
		matrix \(\mathcal{M}\) by entrywise stabilization:
		\[
		\mathcal{M}
		=
		\lim_{\ell\to\infty}M^{(\ell)}.
		\]
		This notation refers to eventual equality of each fixed
		entry, not to convergence in a topology on \(K\).
	\end{algorithm}
	
	\begin{remark}[Normalization]
		\label{rem:normalization}
		If \(A^{(k)}\) is top-anchored cyclically border-regular
		or left-anchored cyclically border-regular, then
		\(a^{(k)}_{0,0}\neq 0\). Hence it can be replaced by
		\[
		\widehat{A}^{(k)}
		=
		\bigl(a^{(k)}_{0,0}\bigr)^{-1}A^{(k)}.
		\]
		This normalization preserves each of the two cyclic
		border properties and both triangular zero patterns,
		and it gives \(\widehat{a}^{(k)}_{0,0}=1\).
		
		Indeed, multiplication of a matrix by a nonzero scalar
		multiplies each \(s\times s\) minor by the \(s\)-th power
		of that scalar and does not change its zero pattern.
	\end{remark}
	
	The following proposition treats the two cyclic border
	properties separately. 

	\begin{proposition}[Kronecker closure of the cyclic border properties]
		\label{prop:closure}
		Let \(A\in K^{d\times d}\) and \(B\in K^{n\times n}\).
		
		\begin{enumerate}
			\item[\textup{(a)}]
			If \(A\) and \(B\) are top-anchored cyclically
			border-regular, then \(A\otimes B\) is top-anchored
			cyclically border-regular.
			
			\item[\textup{(b)}]
			If \(A\) and \(B\) are left-anchored cyclically
			border-regular, then \(A\otimes B\) is left-anchored
			cyclically border-regular.
		\end{enumerate}
	\end{proposition}
	
	\begin{proof}
		We prove part \textup{(a)} in detail and then obtain
		part \textup{(b)} by transposition.
		
		\medskip
		\noindent
		\emph{Proof of \textup{(a)}.}
		Assume that \(A\) and \(B\) are top-anchored cyclically
		border-regular. Write
		\[
		A=(a_{\alpha,\beta})_{0\leq\alpha,\beta<d},
		\qquad
		B=(b_{h,t})_{0\leq h,t<n},
		\qquad
		C=A\otimes B.
		\]
		
		Fix \(1\leq s\leq dn\) and a column offset
		\(0\leq c<dn\). Consider the top-anchored cyclic
		submatrix
		\[
		S=
		\left(C_{i,(c+k)\bmod(dn)}\right)_{0\leq i,k<s}.
		\]
		We must show that \(S\) is nonsingular.
		
		Write
		\[
		s=un+v,
		\qquad
		0\leq v<n.
		\]
		Thus \(0\leq u\leq d\), and \(u=d\) can occur only
		when \(v=0\).
		
		For each selected column, write
		\[
		(c+k)\bmod(dn)=q_kn+t_k,
		\qquad
		0\leq q_k<d,
		\quad
		0\leq t_k<n.
		\]
		For \(t\in\{0,\ldots,n-1\}\), define
		\[
		J_t=\{k\in\{0,\ldots,s-1\}:t_k=t\}.
		\]
		
		Among \(s=un+v\) consecutive cyclic column indices,
		each residue modulo \(n\) occurs either \(u\) or
		\(u+1\) times. More precisely, let
		\[
		f=c\bmod n.
		\]
		If \(v>0\), define the ordered cyclic interval
		\[
		E=
		\bigl(f,(f+1)\bmod n,\ldots,(f+v-1)\bmod n\bigr).
		\]
		Then
		\[
		|J_t|=
		\begin{cases}
			u+1,&t\in E,\\
			u,&t\notin E.
		\end{cases}
		\]
		If \(v=0\), set \(E=\varnothing\).
		
		We make the following important observation on the outer column indices \(q_k\), with \(k\in J_t\). 
		For each fixed \(t\), the outer column indices
		\(q_k\), with \(k\in J_t\) taken in their order of
		occurrence, form a cyclic interval modulo \(d\). They are distinct because \(s\leq dn\). This cyclic interval has length $u$ if $t\notin E$ and $u+1$ else.

		Suppose that
		\[
		Sx=0,
		\qquad
		x=(x_0,\ldots,x_{s-1})^{\mathsf T}\in K^s.
		\]
		We prove that \(x=0\). Since \(S\) is square, this
		will establish its nonsingularity.
		
		First we rewrite \(
		Sx=0\) and \(x=(x_0,\ldots,x_{s-1})^{\mathsf T}\) by using \(S=\left(C_{i,(c+k)\bmod(dn)}\right)_{0\leq i,k<s}	\) with \(C=A\otimes B\). 
		
		Recall that the \(k\)-th selected column of \(C=A\otimes B\)
		has index
		\[
		(c+k)\bmod(dn)=q_kn+t_k.
		\]
		For a row index of the form \(i=\alpha n+h\), where
		\(0\leq\alpha<d\) and \(0\leq h<n\), the definition
		of the Kronecker product gives
		\[
		C_{\alpha n+h,\,q_kn+t_k}
		=
		a_{\alpha,q_k}b_{h,t_k}.
		\]
		Consequently, whenever \(0\leq \alpha n+h<s\), the
		$i$th equation of \(Sx=0\) with \(i=\alpha n+h\) is
		\begin{equation}
			\sum_{k=0}^{s-1}
			a_{\alpha,q_k}b_{h,t_k}x_k=0.
			\label{eq:expanded-kernel}
		\end{equation}
		
		\medskip
		\noindent
		\textbf{Step 1: Separate the equations according to
			the inner column index.}
		
		Since \(s=un+v\), the \(s\) rows of \(S\)
		consist of \(u\) complete row blocks of height $n$ and one incomplete row block of height $v$.
		Thus, for every fixed \(\alpha\) with
		\(0\leq\alpha<u\), equation
		\eqref{eq:expanded-kernel} occurs in the system $Sx=0$ for every
		\(h=0,\ldots,n-1\).
		
		Rewriting the sum \(\sum_{k=0}^{s-1}\) as \(\sum_{t=0}^{n-1}\sum_{k\in J_t}\) and grouping the terms according to \(t_k=t\) for fixed \(\alpha\), \(0\leq\alpha<u\), gives
		
		\[
		0
		=
		\sum_{t=0}^{n-1}
		b_{h,t}
		\left(
		\sum_{k\in J_t}a_{\alpha,q_k}x_k
		\right)
		\qquad(0\leq h<n).
		\]
		For this fixed \(\alpha\), define
		\[
		y^{(\alpha)}_t
		=
		\sum_{k\in J_t}a_{\alpha,q_k}x_k,
		\qquad
		0\leq t<n,
		\]
		where an empty sum is understood to be zero.
		The preceding \(n\) equations can then be written as
		\[
		B
		\begin{pmatrix}
			y^{(\alpha)}_0\\
			\vdots\\
			y^{(\alpha)}_{n-1}
		\end{pmatrix}
		=0.
		\]
		
		Top-anchored cyclic border-regularity of \(B\), applied
		with size \(n\) and offset zero, implies that \(B\) is
		nonsingular. Hence
		\[
		y^{(\alpha)}_t=0
		\qquad(0\leq t<n).
		\]
		Since this argument applies to every
		\(\alpha=0,\ldots,u-1\), we obtain
		\begin{equation}
			\sum_{k\in J_t}a_{\alpha,q_k}x_k=0
			\qquad
			(0\leq\alpha<u,\ 0\leq t<n).
			\label{eq:grouped-equations}
		\end{equation}
		
		The important point is that
		\eqref{eq:grouped-equations} no longer mixes different
		sets \(J_t\): for each fixed \(t\), it involves only
		the unknowns \(x_k\) with \(k\in J_t\). 
		
		If \(u=0\), there are no complete row blocks and
		\eqref{eq:grouped-equations} is an empty family of
		equations. This case will also be covered below.
		Note that for fixed $t$, if $t\notin E$ we have $u$ unknowns and $u$ equations in \eqref{eq:grouped-equations} (see Step 2, below) else we have $u+1$ unknowns and $u$ equations (see Step 3, below).

		\medskip
		\noindent
		\textbf{Step 2: Eliminate the groups containing
			exactly \(u\) unknowns.}

		Fix \(t\notin E\). Then \(|J_t|=u\).
		If \(u=0\), the set \(J_t\) is empty, so there is
		nothing to prove for this \(t\).
		
		Suppose \(u\geq 1\), and list the elements of \(J_t\)
		in increasing order:
		\[
		J_t=\{k_0<k_1<\cdots<k_{u-1}\}.
		\]
		Note, each $k_j$ can be written as $k_j=q_{k_j}n+t$, and successive selected columns with the same inner
		index \(t\) are \(n\) positions apart. Therefore
		their outer indices increase by one modulo \(d\).
		Writing \(q=q_{k_0}\), we have
		\[
		q_{k_j}=(q+j)\bmod d
		\qquad(0\leq j<u).
		\]
		
		For this \(t\), the equations
		\eqref{eq:grouped-equations} form the square system
		\[
		D_t
		\begin{pmatrix}
			x_{k_0}\\
			\vdots\\
			x_{k_{u-1}}
		\end{pmatrix}
		=0,
		\]
		where
		\[
		D_t
		=
		\left(
		a_{\alpha,(q+j)\bmod d}
		\right)_{0\leq\alpha,j<u}.
		\]
		This is a top-anchored cyclic \(u\times u\)
		submatrix of \(A\). It is nonsingular by the assumed
		top-anchored cyclic border-regularity of \(A\).
		Consequently,
		\begin{equation}
			x_k=0
			\qquad
			\text{for every }k\in J_t
			\text{ with }t\notin E.
			\label{eq:vanishing-outside-E}
		\end{equation}
		
		If \(v=0\), then \(E=\varnothing\), so every group
		has now been eliminated. In this case \(x=0\),
		and the proof that \(S\) is nonsingular is complete.
		
		For the rest of the argument, assume \(v>0\).
		In particular, \(u<d\), so row \(u\) of \(A\)
		is defined.
		
		\medskip
		\noindent
		\textbf{Step 3: Use the remaining \(v\) rows to
			obtain one additional equation for each surviving
			group.}
		
		The groups that have not yet been eliminated are
		precisely those with \(t\in E\).
		Each such group contains \(u+1\) unknowns, $x_k$, $k\in J_t$, whereas
		\eqref{eq:grouped-equations} has so far supplied
		only \(u\) equations for it.
		
		The remaining rows of \(S\) have indices
		\[
		un,\ un+1,\ \ldots,\ un+v-1.
		\]
		They correspond to the outer row index \(\alpha=u\)
		and inner row indices \(h=0,\ldots,v-1\).
		Their equations are
		\[
		0
		=
		\sum_{k=0}^{s-1}
		a_{u,q_k}b_{h,t_k}x_k
		\qquad(0\leq h<v).
		\]
		Analogously to \eqref{eq:expanded-kernel} we rewrite 
			\[
		0
		=
		\sum_{t=0}^{n-1}
		b_{h,t}
		\left(
		\sum_{k\in J_t}a_{u,q_k}x_k
		\right)=\sum_{t\in E}
		b_{h,t}
		\left(
		\sum_{k\in J_t}a_{u,q_k}x_k
		\right)+\sum_{t\notin E}
		b_{h,t}
		\left(
		\sum_{k\in J_t}a_{u,q_k}x_k
		\right)
		\qquad(0\leq h<v).
		\]
		
		For every index \(k\) with \(t_k\notin E\), equation
		\eqref{eq:vanishing-outside-E}, applied with \(t=t_k\),
		therefore gives \(x_k=0\). Hence every term
		\(a_{u,q_k}b_{h,t_k}x_k\) with \(t_k\notin E\)
		vanishes, regardless of the values of the matrix entries.
		
		Consequently, the $v$ row equations to the outer row index \(\alpha=u\)
		and inner row indices \(h=0,\ldots,v-1\) reduce to
		\[
		\begin{aligned}
			0			&=
			\sum_{t\in E}b_{h,t}
			\left(
			\sum_{k\in J_t}a_{u,q_k}x_k
			\right),
			\qquad 0\leq h<v,
		\end{aligned}
		\]
		Since \(E\) contains \(v\) distinct elements,
		\(
		|J_t|=u+1\) for \(t\in E\), 		
		and the sets \(J_t\) are pairwise disjoint, there are precisely
		\[
		v(u+1)
		\]
		remaining potentially nonzero unknowns:
		\[
		x_k,\qquad k\in\bigcup_{t\in E}J_t.
		\]

	Extending the notation from Step 1 to the outer row
	index \(\alpha=u\), define
	\[
	y_t^{(u)}
	=
	\sum_{k\in J_t}a_{u,q_k}x_k
	\qquad(t\in E).
	\]
	Recall that \(E\), in its cyclic order, is
	\[
	E=(e_0,\ldots,e_{v-1}),
	\qquad
	e_j=(f+j)\bmod n.
	\]
	The remaining row equations therefore become
	\[
	B_E
	\begin{pmatrix}
		y_{e_0}^{(u)}\\
		\vdots\\
		y_{e_{v-1}}^{(u)}
	\end{pmatrix}
	=0,
	\]
	where
	\[
	B_E
	=
	\left(
	b_{h,(f+j)\bmod n}
	\right)_{0\leq h,j<v}.
	\]
	The matrix \(B_E\) is a top-anchored cyclic
	\(v\times v\) submatrix of \(B\).
	It is nonsingular by the top-anchored cyclic
	border-regularity of \(B\). Hence
	\begin{equation}
		y_t^{(u)}
		=
		\sum_{k\in J_t}a_{u,q_k}x_k
		=0
		\qquad(t\in E).
		\label{eq:additional-equations}
	\end{equation}

		Thus the final \(v\) rows have supplied exactly
		the missing equation for each of the \(v\)
		surviving groups.
		
		\medskip
		\noindent
		\textbf{Step 4: Eliminate the groups containing
			\(u+1\) unknowns.}
		
		Fix \(t\in E\), and write
		\[
		J_t=\{k_0<k_1<\cdots<k_u\}.
		\]
		Combining \eqref{eq:grouped-equations} with
		\eqref{eq:additional-equations}, we obtain
		\[
		\sum_{j=0}^{u}
		a_{\alpha,q_{k_j}}x_{k_j}=0
		\qquad(0\leq\alpha\leq u).
		\]
		As observed after the definition of $J_t$, the outer column indices $q_k$ are cyclically
		consecutive. If \(q=q_{k_0}\), then
		\[
		q_{k_j}=(q+j)\bmod d
		\qquad(0\leq j\leq u).
		\]
		Therefore the preceding equations form the square
		system
		\[
		\widetilde{D}_t
		\begin{pmatrix}
			x_{k_0}\\
			\vdots\\
			x_{k_u}
		\end{pmatrix}
		=0,
		\]
		with
		\[
		\widetilde{D}_t
		=
		\left(
		a_{\alpha,(q+j)\bmod d}
		\right)_{0\leq\alpha,j\leq u}.
		\]
		This is a top-anchored cyclic
		\((u+1)\times(u+1)\) submatrix of \(A\).
		Since \(u+1\leq d\), the top-anchored cyclic
		border-regularity of \(A\) shows that
		\(\widetilde{D}_t\) is nonsingular. Hence
		\[
		x_{k_0}=\cdots=x_{k_u}=0.
		\]
		
		This argument also covers \(u=0\): in that case
		\(\widetilde{D}_t\) is a \(1\times1\) matrix
		whose entry lies in the first row of \(A\) and
		is nonzero by top-anchored cyclic border-regularity.
		
		Every index \(k\in\{0,\ldots,s-1\}\) belongs to
		exactly one set \(J_t\). Steps 2 and 4 therefore
		show that all coordinates of \(x\) vanish.
		Thus \(\ker S=\{0\}\), and \(S\) is nonsingular.
		
		We have proved that every top-anchored cyclic
		square submatrix of \(C=A\otimes B\) is nonsingular.
		This proves part \textup{(a)}.
		
		\medskip
		\noindent
		\emph{Proof of \textup{(b)}.}
		Assume now that \(A\) and \(B\) are left-anchored
		cyclically border-regular. Then \(A^{\mathsf T}\) and
		\(B^{\mathsf T}\) are top-anchored cyclically
		border-regular. Moreover,
		\[
		(A\otimes B)^{\mathsf T}
		=
		A^{\mathsf T}\otimes B^{\mathsf T}.
		\]
		By part \textup{(a)}, the matrix
		\((A\otimes B)^{\mathsf T}\) is top-anchored cyclically
		border-regular. Thus \(A\otimes B\) is left-anchored cyclically
		border-regular.
	%
	\end{proof}
	
	\begin{lemma}[Preservation of triangular zero patterns]
		\label{lem:triangular}
		Let \(A\in K^{d\times d}\) and \(B\in K^{n\times n}\).
		
		\begin{enumerate}
			\item[\textup{(a)}]
			If \(A\) and \(B\) are upper-antidiagonal-triangular,
			then \(A\otimes B\) is upper-antidiagonal-triangular.
			
			\item[\textup{(b)}]
			If \(A\) and \(B\) are upper-triangular, then
			\(A\otimes B\) is upper-triangular.
		\end{enumerate}
	\end{lemma}
	
	\begin{proof}
		Write a row index and a column index as
		\[
		r=\alpha n+h,
		\qquad
		c=\beta n+t,
		\]
		where \(0\leq\alpha,\beta<d\) and \(0\leq h,t<n\).
		The corresponding entry is
		\[
		(A\otimes B)_{r,c}=a_{\alpha,\beta}b_{h,t}.
		\]
		
		For part \textup{(a)}, suppose that \(A\) and \(B\)
		are upper-antidiagonal-triangular. If the displayed
		entry is nonzero, then
		\[
		\alpha+\beta\leq d-1,
		\qquad
		h+t\leq n-1.
		\]
		Consequently,
		\[
		r+c
		=
		(\alpha+\beta)n+h+t
		\leq
		(d-1)n+n-1
		=
		dn-1.
		\]
		Thus every entry with \(r+c\geq dn\) is zero, proving
		that \(A\otimes B\) is upper-antidiagonal-triangular.
		
		For part \textup{(b)}, suppose that \(A\) and \(B\)
		are upper-triangular. If
		\((A\otimes B)_{r,c}\neq 0\), then
		\[
		\alpha\leq\beta,
		\qquad
		h\leq t.
		\]
		If \(\alpha=\beta\), it follows that \(r\leq c\).
		If \(\alpha<\beta\), then
		\[
		r\leq \alpha n+n-1<(\alpha+1)n\leq\beta n\leq c.
		\]
		Hence a nonzero entry can occur only when \(r\leq c\).
		Therefore \(A\otimes B\) is upper-triangular.
	\end{proof}
	
	\begin{theorem}[Top-anchored construction]
		\label{thm:top}
		Suppose that every ingredient matrix \(A^{(k)}\)
		in Algorithm~\ref{algo:1} is top-anchored cyclically
		border-regular. Then every matrix \(M^{(\ell)}\)
		produced by the algorithm is top-anchored cyclically
		border-regular.
		
		If, in addition,
		\[
		a^{(k)}_{0,0}=1
		\qquad(k\geq 1),
		\]
		then the infinite matrix
		\[
		\mathcal{M}
		=
		\lim_{\ell\to\infty}M^{(\ell)}
		\]
		is top-anchored border-regular.
	\end{theorem}
	
	\begin{proof}
		The finite assertion follows by induction on \(\ell\)
		from Proposition~\ref{prop:closure}\textup{(a)}.
		The initial matrix \(M^{(0)}=(1)\) has the required
		property.
		
		Under the normalization \(a^{(k)}_{0,0}=1\), the
		matrices \(M^{(\ell)}\) are nested, so
		Algorithm~\ref{algo:1} defines \(\mathcal{M}\) by
		entrywise stabilization.
		
		To prove top-anchored border-regularity, fix \(s\geq 1\)
		and \(c\geq 0\). Since \(d_k\geq 2\), we have
		\(m_\ell\to\infty\). Choose \(\ell\) so large that
		\[
		m_\ell\geq c+s.
		\]
		The top-anchored \(s\times s\) submatrix of
		\(\mathcal{M}\) beginning at column \(c\) coincides
		with the corresponding non-wrapping submatrix of
		\(M^{(\ell)}\). It is nonsingular by the top-anchored
		cyclic border-regularity of \(M^{(\ell)}\).
	\end{proof}
	
	\begin{theorem}[Left-anchored construction]
		\label{thm:left}
		Suppose that every ingredient matrix \(A^{(k)}\)
		in Algorithm~\ref{algo:1} is left-anchored cyclically
		border-regular. Then every matrix \(M^{(\ell)}\)
		produced by the algorithm is left-anchored cyclically
		border-regular.
		
		If, in addition,
		\[
		a^{(k)}_{0,0}=1
		\qquad(k\geq 1),
		\]
		then the infinite matrix
		\[
		\mathcal{M}
		=
		\lim_{\ell\to\infty}M^{(\ell)}
		\]
		is left-anchored border-regular.
	\end{theorem}
	
	\begin{proof}
		The finite assertion follows by induction on \(\ell\)
		from Proposition~\ref{prop:closure}\textup{(b)}.
		The initial matrix \(M^{(0)}=(1)\) has the required
		property.
		
		Under the normalization \(a^{(k)}_{0,0}=1\), the
		matrices \(M^{(\ell)}\) are nested, so the infinite
		matrix \(\mathcal{M}\) is defined by entrywise
		stabilization.
		
		Fix \(s\geq 1\) and \(r\geq 0\). Choose \(\ell\)
		so large that
		\[
		m_\ell\geq r+s.
		\]
		The left-anchored \(s\times s\) submatrix of
		\(\mathcal{M}\) beginning at row \(r\) coincides
		with the corresponding non-wrapping submatrix of
		\(M^{(\ell)}\). It is nonsingular by the left-anchored
		cyclic border-regularity of \(M^{(\ell)}\).
		Thus \(\mathcal{M}\) is left-anchored border-regular.
	\end{proof}
	
	\begin{theorem}[Antidiagonal-triangular construction]
		\label{thm:antidiagonal}
		Suppose that every ingredient matrix \(A^{(k)}\)
		in Algorithm~\ref{algo:1} is
		upper-antidiagonal-triangular. Then every matrix
		\(M^{(\ell)}\) produced by the algorithm is
		upper-antidiagonal-triangular.
		
		If, in addition,
		\[
		a^{(k)}_{0,0}=1
		\qquad(k\geq 1),
		\]
		then the infinite matrix
		\[
		\mathcal{M}
		=
		\lim_{\ell\to\infty}M^{(\ell)}
		\]
		is \((m_\ell)_{\ell\geq 1}\)-upper-antidiagonal-triangular.
	\end{theorem}
	
	\begin{proof}
		The finite assertion follows by induction on \(\ell\)
		from Lemma~\ref{lem:triangular}\textup{(a)}.
		
		Under the normalization \(a^{(k)}_{0,0}=1\), the
		matrices are nested and define \(\mathcal{M}\) by
		entrywise stabilization. Its upper-left
		\(m_\ell\times m_\ell\) submatrix is exactly
		\(M^{(\ell)}\), which is upper-antidiagonal-triangular.
	\end{proof}
	
	\begin{theorem}[Upper-triangular construction]
		\label{thm:upper}
		Suppose that every ingredient matrix \(A^{(k)}\)
		in Algorithm~\ref{algo:1} is upper-triangular.
		Then every matrix \(M^{(\ell)}\) produced by the
		algorithm is upper-triangular.
		
		If, in addition,
		\[
		a^{(k)}_{0,0}=1
		\qquad(k\geq 1),
		\]
		then the infinite matrix
		\[
		\mathcal{M}
		=
		\lim_{\ell\to\infty}M^{(\ell)}
		\]
		is upper-triangular.
	\end{theorem}
	
	\begin{proof}
		The finite assertion follows by induction on \(\ell\)
		from Lemma~\ref{lem:triangular}\textup{(b)}.
		
		Under the normalization \(a^{(k)}_{0,0}=1\), the
		matrices are nested and define \(\mathcal{M}\) by
		entrywise stabilization. Fix \(i>j\). Since
		\(m_\ell\to\infty\), we can choose \(\ell\) with
		\(i,j<m_\ell\). The entry \(\mathcal{M}_{i,j}\)
		then equals the corresponding entry of
		\(M^{(\ell)}\), which is zero because \(M^{(\ell)}\)
		is upper-triangular. Hence \(\mathcal{M}\) is
		upper-triangular.
	\end{proof}
	
	\begin{remark}
		Theorems~\ref{thm:top}, \ref{thm:left},
		\ref{thm:antidiagonal}, and \ref{thm:upper} can be
		applied independently. If the ingredient matrices
		have several of the stated properties, then the
		corresponding conclusions hold simultaneously.
		The compatibility restriction in
		Remark~\ref{rem:compatibility} should be kept in mind.
	\end{remark}
	
	\section{Examples and comparison with superregularity}
	\label{sec:examples}
	
	\begin{example}[The binary Pascal matrix]
		\label{ex:binary}
		Let
		\[
		H=
		\begin{pmatrix}
			1&1\\
			1&0
		\end{pmatrix},
		\qquad
		A^{(k)}=H
		\quad(k\geq 1).
		\]
		The matrix \(H\) is both top-anchored and
		left-anchored cyclically border-regular over every
		field: all entries in its first row and first column
		are nonzero, and \(\det H=-1\neq 0\).
		It is also upper-antidiagonal-triangular.
		
		The construction gives
		\[
		M^{(\ell)}=H^{\otimes\ell},
		\qquad
		m_\ell=2^\ell,
		\]
		with the recursion
		\[
		M^{(\ell)}
		=
		\begin{pmatrix}
			M^{(\ell-1)}&M^{(\ell-1)}\\
			M^{(\ell-1)}&0
		\end{pmatrix}.
		\]
		By Lucas's theorem, these are the upper-left
		\(2^\ell\times 2^\ell\) truncations of
		\(\mathcal{P}\bmod 2\), with the binary entries
		interpreted in \(K\).
		
		Thus the binary Pascal matrix is both top-anchored
		and left-anchored border-regular over every field and is
		\((2^\ell)_{\ell\geq 1}\)-upper-antidiagonal-triangular.
		For related determinant results, see \cite{mereb}.
	\end{example}
	
	\begin{example}[An upper-triangular construction]
		\label{ex:upper-triangular}
		Let
		\[
		U=
		\begin{pmatrix}
			1&1\\
			0&1
		\end{pmatrix},
		\qquad
		A^{(k)}=U
		\quad(k\geq 1).
		\]
		The matrix \(U\) is upper-triangular and top-anchored
		cyclically border-regular over every field. Indeed,
		its first-row entries are nonzero and \(\det U=1\);
		the cyclic \(2\times2\) minor obtained by exchanging
		its columns has determinant \(-1\).
		
		Thus \(M^{(\ell)}=U^{\otimes\ell}\) is
		upper-triangular and top-anchored cyclically
		border-regular for every \(\ell\).
		For example,
		\[
		M^{(2)}
		=
		\begin{pmatrix}
			1&1&1&1\\
			0&1&0&1\\
			0&0&1&1\\
			0&0&0&1
		\end{pmatrix}.
		\]
		The normalized construction gives an infinite
		upper-triangular, top-anchored border-regular matrix. Note that this infinite matrix together with the infinite identity matrix is useful for constructing two dimensional sequences with excellent distribution properties (see, for example, \cite[Corollary~2.5]{Hofer25}). Furthermore, similarly, as in \cite{Hofer25} any infinite top-anchored border-regular matrix together with the infinite identity matrix over a finite field can be used to construct two dimensional sequences with excellent distribution properties. So our Algorithm~\ref{algo:1} can be used to identify a new family of two dimensional sequences with excellent distribution properties. 
		
		Note that, the matrix \(U\) is not left-anchored cyclically
		border-regular, since \(u_{1,0}=0\).
		This illustrates Remark~\ref{rem:compatibility}.
	\end{example}
	
	\begin{example}[Pascal matrices modulo a prime]
		\label{ex:prime}
		Let \(p\) be prime, and define
		\[
		P_p
		=
		\left(
		\binom{i+j}{j}\bmod p
		\right)_{0\leq i,j<p}
		\in\F_p^{p\times p}.
		\]
		We verify that \(P_p\) has both cyclic border
		properties and is upper-antidiagonal-triangular.
		
		First, Lucas's theorem implies
		\[
		\binom{i+j}{j}\equiv 0\pmod p
		\qquad
		\text{if }0\leq i,j<p
		\text{ and }i+j\geq p.
		\]
		Hence \(P_p\) is upper-antidiagonal-triangular.
		Its antidiagonal entries are nonzero because
		\[
		\binom{p-1}{j}\equiv(-1)^j\pmod p.
		\]
		
		For non-wrapping border minors, use the integer identity
		\begin{equation}
			\det\left(
			\binom{i+c+j}{i}
			\right)_{0\leq i,j<s}
			=1
			\qquad(c\geq 0,\ s\geq 1)
			\label{eq:pascal-minor}
		\end{equation}
		(see, for example, \cite[Theorem~1.3]{BicknellHogart1978}).
		
		Reducing \eqref{eq:pascal-minor} modulo \(p\)
		shows that all non-wrapping top-anchored border
		minors of \(P_p\) are nonsingular. The same holds
		for left-anchored minors by symmetry, i.e. \(P_p^{\mathsf T} =P_p\).
		
		Consider a wrapping top-anchored minor of size \(s\)
		with column offset \(c\), so \(c+s>p\).
		Set \(t=p-c\), so \(1\leq t<s\).
		With its columns in cyclic order, the minor has
		block form
		\[
		\begin{pmatrix}
			T&X\\
			0&L
		\end{pmatrix}.
		\]
		Here \(T\) is the submatrix in rows
		\(0,\ldots,t-1\) and columns \(c,\ldots,p-1\).
		It is upper-antidiagonal-triangular with nonzero
		antidiagonal entries.
		The block \(L\) is the non-wrapping left-anchored
		submatrix in rows \(t,\ldots,s-1\) and columns
		\(0,\ldots,s-t-1\).
		Both blocks are nonsingular, so the wrapping
		minor is nonsingular as well.
		Symmetry gives the corresponding left-anchored
		condition.
		
		Thus \(P_p\) is both top-anchored and left-anchored
		cyclically border-regular.
		Taking \(A^{(k)}=P_p\) gives
		\[
		M^{(\ell)}=P_p^{\otimes\ell}.
		\]
		Lucas's theorem identifies this matrix with the
		upper-left \(p^\ell\times p^\ell\) truncation
		of \(\mathcal{P}\bmod p\).
		Therefore the infinite Pascal matrix modulo \(p\)
		is both top-anchored and left-anchored border-regular
		and is
		\((p^\ell)_{\ell\geq 1}\)-upper-antidiagonal-triangular.
	\end{example}
	
	\begin{remark}[Mixed ingredient sequences]
		The matrices \(A^{(k)}\) need not have the same
		dimension or arise from the same construction.
		For each of the properties treated in
		Theorems~\ref{thm:top}, \ref{thm:left},
		\ref{thm:antidiagonal}, and \ref{thm:upper}, any
		sequence of normalized ingredient matrices over a
		common field \(K\) having that property gives an
		infinite matrix with the corresponding conclusion.
		The truncation sizes are
		\[
		m_\ell=d_1d_2\cdots d_\ell.
		\]
	\end{remark}
	
	\begin{remark}[Comparison with superregularity]
		\label{rem:superregular}
		Superregular matrices occur in coding theory and
		related areas; see, for example,
		\cite{HutchinsonRosenthalSmarandache2005,
			HutchinsonSmarandacheTrumpf2008,
			AlmeidaNappPinto2013,
			AlmeidaNappPinto2016,
			LacanFimes2004}.
		Because terminology varies, we specify the
		zero-pattern interpretation used in this comparison.
		
		For the prescribed upper-antidiagonal-triangular
		pattern, call a matrix \emph{superregular} if every
		square submatrix whose determinant is not identically
		zero under that prescribed pattern has nonzero
		determinant.
		
		Such a matrix is both top-anchored and left-anchored
		cyclically border-regular. 
		
		The converse fails even if both cyclic border
		properties are required. By Example~\ref{ex:binary},
		\[
		H^{\otimes 2}
		=
		\begin{pmatrix}
			1&1&1&1\\
			1&0&1&0\\
			1&1&0&0\\
			1&0&0&0
		\end{pmatrix}
		\]
		is both top-anchored and left-anchored cyclically
		border-regular and is upper-antidiagonal-triangular
		over every field.
		However, its submatrix in rows \(0,1\) and
		columns \(0,2\) is
		\[
		\begin{pmatrix}
			1&1\\
			1&1
		\end{pmatrix},
		\]
		which is singular and is not forced to be singular
		by the prescribed zero pattern.
		
		In particular, requiring both cyclic border properties
		together with this zero pattern is strictly weaker than
		superregularity in the stated sense.
		Example~\ref{ex:binary} also shows that matrices with
		both cyclic border properties and the antidiagonal
		zero pattern exist in arbitrarily large dimensions
		over every field.
	\end{remark}
	
	\section*{Acknowledgments}
	
	
	AI tools (GPT-6 Astra), were used to assist with literature searches,
	language editing, and revisions to the mathematical
	exposition, including the presentation of the proof.
	The construction was developed by the author.
	The author is responsible for verifying the mathematical
	arguments, references, and final text.

\end{document}